\documentclass[11pt]{article}
\usepackage[margin=1.15in]{geometry}
\usepackage{amsmath,amssymb,amsthm}
\usepackage[hidelinks]{hyperref}

\newtheorem{theorem}{Theorem}[section]
\newtheorem{proposition}{Proposition}[section]
\newtheorem{lemma}[theorem]{Lemma}

\numberwithin{equation}{section}

\title{Convexity of extreme Stokes waves in finite depth}
\author{Evgeniy Lokharu}

\begin{document}
\maketitle

\begin{abstract}
We prove the long-standing conjecture about the convexity of extreme Stokes waves in finite depth. Our argument is based on an application of the elliptic maximum principle to a carefully chosen function combined with a local asymptotic analysis near the crest.
\end{abstract}

\section{Introduction}

In his discussion of periodic gravity waves of greatest height, Stokes
\cite[pp.~225--228]{stokes} considered the limiting case in which the
fluid velocity at the crest equals the speed of propagation of the wave.
In the moving frame the crest is a stagnation point. Stokes predicted
that the free surface forms an angle of \(120^\circ\) there. He also
asked whether the inclination of the surface to the horizontal
increases steadily from zero at the trough to \(30^\circ\) at the crest,
or whether the profile has points of inflection. This second
question, known as Stokes' convexity conjecture, is the subject of
the present paper.

Krasovskii \cite{krasovskii} constructed periodic waves with any
prescribed maximum inclination strictly between \(0\) and \(\pi/6\).
Whether the relative speed at the crest could be made arbitrarily
small remained open until Keady and Norbury \cite{kn} applied global
bifurcation theory to Nekrasov's integral equation. Toland \cite{toland}
then obtained an extreme periodic wave in infinite depth as a limit of
regular waves. For periodic and solitary waves of extreme form in
finite depth, see Amick and Toland \cite{atperiodic,atsolitary} and
\cite[Section~2]{aft}. Kozlov and Lokharu \cite{klglobal} extend the existence theory to waves with
vorticity.

The conjecture concerning the crest angle was proved independently
by Amick, Fraenkel and Toland \cite{aft} and by Plotnikov
\cite{plotnikov}. Fraenkel \cite{fraenkel} later gave a constructive
proof of the existence of an extreme periodic wave in infinite depth
with a \(120^\circ\) corner at the crest. For a geometric approach to
the angle problem, see Varvaruca and Weiss \cite{vw}.

The angle theorem leaves open how the inclination varies between
the trough and the crest. In deep water, McLeod \cite{mcleod1997}
showed that the inclination of smooth waves can exceed \(30^\circ\)
near the crest even for arbitrarily small relative crest speeds. In a remarkable paper, 
Plotnikov and Toland \cite{pt} established the existence of an extreme
periodic wave in infinite depth with a convex profile between
consecutive crests, which proves the convexity along the connected continuum of extreme waves.

In this paper, we prove that in water of finite depth the profile of every extreme
Stokes wave satisfies \(\eta''(x)>0\) between consecutive crests (Theorem~\ref{thm:main}). Our argument is based on a combination of a local analysis near the crest (as in \cite{Amick1987OnTB} for deep waves) and elliptic maximum principles.

\section{Problem formulation and the structure of the proof}

Consider the two-dimensional water wave problem for traveling irrotational waves of finite depth. Take gravity to be one and place the bed at $y=0$. Let $\eta$ be the
surface elevation and $\psi$ the relative stream function. Assume the crest
is at $x=0$ and the adjacent trough at $x=l$. On the half-period
$\Omega=\{0<x<l,\ 0<y<\eta(x)\}$ the governing equations are
\begin{equation}\label{eq:physical}
\begin{aligned}
 \Delta\psi&=0 &&\text{in }\Omega,\\
 \psi&=0,\qquad \tfrac12|\nabla\psi|^2+y=r
     &&\text{on }y=\eta(x),\\
 \psi&=-m &&\text{on }y=0.
\end{aligned}
\end{equation}
Here $r$ is the Bernoulli constant and $m>0$ is the relative mass flux. We are interested in properties of extreme Stokes waves, for which $\nabla\psi(0,\eta(0))=0$, so that
$\eta(0)=r$ by the Bernoulli equation. We recall that every Stokes wave satisfy $\psi_x > 0$ in $\Omega$ (and also at the surface strictly between the crest and the trough) and $\psi_x = 0$ for $x = 0,l$. We also recall that 
\[
    |\nabla \psi| = O(|x|+|r-y|)^{1/2}, \ \  \eta'(0+) = -1/\sqrt{3}
\]
near the crest, which is given by the Stokes corner asymptotics (see \cite{vw}). \\

Our main result now reads as follows.

\begin{theorem}\label{thm:main}
Every finite-depth extreme Stokes wave satisfies $\eta''>0$
between consecutive crests. 
\end{theorem}

Our argument is essentially based on an application of the elliptic maximum principle to carefully designed functions together with a local non-degeneracy property. The central object is the harmonic function
\begin{equation}\label{eq:W}
 W=\tfrac32\psi-x\psi_x+(r-y)\psi_y.
\end{equation}
It is defined in terms of the stream function corresponding to an extreme solution. Note that $W$ is continuously differentiable up to the boundary (including the extreme crest), which follows from the Stokes corner regularity. In particular, we have $\nabla \psi = O(|x| + |r-y|)^{1/2}$. A direct computation shows that $W_x > 0$ along the flat bottom of $\Omega$ and $W_y > 0$ on the vertical below the trough. Thus, $W$ is strictly increasing along the boundary from the bottom point below the crest to the trough (moving in the counterclockwise direction). The main property of $W$ is stated below.

\begin{lemma}\label{lem:crest-sign}
Everywhere below the crest, we have $W(0,y)<0$ for $0\le y<r$.
\end{lemma}

The proof of this lemma is based on a nodal set analysis and the following local result.

\begin{proposition}\label{lem:leading} Introduce polar coordinates near the crest $(x,y-r)=R(\sin\theta,-\cos\theta)$. Then there are a positive number $\mu$ and a real $A\ne0$ such that
\begin{equation}\label{eq:leading}
 W=A R^\mu\cos(\mu\theta)+o(R^\mu),\qquad
 -\mu\tan(\pi\mu/3)=\sqrt3/2.
\end{equation}
In particular the nodal set of $W$ has at least one arc (since $\mu > 3/2$) and at most finitely many arcs leaving the crest into $\Omega$ at interior angles. 
\end{proposition}

We need an exact asymptotic to prove Lemma \ref{lem:crest-sign}, but during the proof of the lemma we will actually show that $A < 0$ and there is only one nodal arc leaving the crest, connected either to the bottom or the trough line (but not the crest line or the surface). In particular, $\mu$ is the smallest positive root of the corresponding equation. This agrees with a similar result in the infinite depth case; see \cite{Amick1987OnTB} and \cite{mcleod}. \\

\section{Proof of Proposition \ref{lem:leading}}

Our argument for the finite depth case is based on an asymptotic analysis near the crest, similar to the one made in \cite{kl} for rotational extreme waves. In particular, just as in \cite{kl}, we need to reformulate the problem locally near the crest using a logarithmic transformation as follows.

Let \(R=e^{-t}\) and measure the angle \(\theta\) from the downward
vertical. Set
\[
 (x,y-r)=R(\sin\theta,-\cos\theta).
\]
Write the surface as \(\theta=h(t)\). Near the crest the fluid occupies
\(S=\{t>T,\ 0<\theta<h(t)\}\). The \(120^\circ\) Stokes corner gives
\(h(t)\to \pi/3\) as \(t\to\infty\). Let \(w(t,\theta)=W(x,y)\). Then
\[
    w_{tt}+w_{\theta\theta} = 0 \ \ \text{in} \ \ S.
\]
Crest-line symmetry makes \(W\) even in \(x\), so \(w_\theta(t,0)=0\). Along the upper boundary, we have
\[
    w(t,h(t)) = -e^{-3t/2}\sqrt{2\cos h(t)}
                  \frac{h'(t)}{\sqrt{1+h'(t)^2}},
\]
while the Bernoulli equation gives
\[
 w_\theta-h' w_t
 =\left(\frac{h''}{1+h'^2}-\frac32h'+\frac12\tan h\right)w .
\]
Next, we apply the flattening transformation
\[
    z = \frac{\pi}{3} \frac{\theta}{h(t)}
\]
and put $v(t,z) = w(t,\theta)$. A direct, but relatively long computation, then gives the following system of equations for $v$:
\begin{align}
 \Delta v
 &= 2z\frac{h'}h\,v_{tz}
 +\left(1-\frac{(\pi/3)^2+z^2(h')^2}{h^2}\right)v_{zz}
 +z\left(\frac{h''}h-2\frac{(h')^2}{h^2}\right)v_z ,
 && 0<z< \tfrac{\pi}{3}, \label{eq:final-pde}\\[3pt]
 v_z&=0, && z=0, \label{eq:final-axis}\\[3pt]
 v_z-\frac{\sqrt3}{2}v
 &=\frac{2hh'}{(\pi/3)(1+(h')^2)}\,v_t
   +\frac12\left(\frac h{\pi/3}\tan h-\sqrt3\right)v =:B(v) ,
 && z= \tfrac{\pi}{3}. \label{eq:final-robin}
\end{align}
Let us consider the linear problem first:
\begin{align}
 \Delta u
 &= 0 ,
 && 0<z< \tfrac{\pi}{3}, \label{eq:final-pde1}\\[3pt]
 u_z&=0, && z=0, \label{eq:final-axis1}\\[3pt]
 u_z-\frac{\sqrt3}{2}u
 &=0 ,
 && z= \tfrac{\pi}{3}. \label{eq:final-robin1}
\end{align}
The decaying modes are
\[
    \phi_j(z) e^{-\mu_j t},
\]
where $\phi_j$ are the eigenfunctions of the corresponding Sturm-Liouville operator:
\[
    - \phi_j '' = \mu_j^2 \phi_j, \ \ \phi_j'(0) = 0, \ \ \phi_j'(\pi/3) - \tfrac{\sqrt{3}}{2} \phi_j(\pi/3) = 0.
\]
We find that positive eigenvalues solve the equation 
\[
    \mu_j \tan(\tfrac{\pi}{3} \mu_j) = - \frac{\sqrt{3}}{2}.
\]
The negative eigenvalues are not relevant for us because of the a priori exponential decay of $v$. Once the hyperexponential has been excluded, one can apply \cite[Theorem 4]{naz} to obtain the leading order asymptotics, which is naturally given by a decaying solution of the corresponding linear problem. The main difficulty is to exclude a hyperexponential decay. For this purpose we will prove the following proposition. \\

Consider the system
\begin{align} 
 u_{tt} + u_{zz}
 &= f ,
 && 0<z< \tfrac{\pi}{3}, \label{eq:sysf1}\\[3pt]
 u_z&=0, && z=0, \label{eq:sysf2}\\[3pt]
 u_z-\kappa_0 u
 &=g ,
 && z= \tfrac{\pi}{3}. \label{eq:sysf3}
\end{align}
for some $\kappa_0 \in \mathbb{R}$. For given $\sigma > 0$ we define the norm
\[
 \|u\|_\sigma^2=\int_{\mathbb R}\int_0^{\tfrac{\pi}{3}}
             e^{2\sigma t}|u(t,z)|^2\,dz\,dt 
\]
inside the strip with a natural extension to functions defined at the upper boundary. 

\begin{lemma} \label{lem:fourier}
Let $\kappa_0\in\mathbb R$ and let $u\in C^2(\mathbb R\times[0,\tfrac{\pi}{3}])$
be compactly supported with respect to $t$ and solves \eqref{eq:sysf1} - \eqref{eq:sysf3}. Then for every weight
\begin{equation}\label{gf:weights}
 \sigma=3\left(j+\frac12\right),
 \qquad j=1,2,\ldots,
\end{equation}
satisfying $\sigma\ge 2|\kappa_0|$, we have
\begin{equation}\label{gf:weighted}
\begin{aligned}
 \sigma\|u\|_\sigma+\|\nabla u\|_\sigma
 &+\sigma\|u(\cdot,\tfrac{\pi}{3})\|_\sigma
     +\|u_t(\cdot,\tfrac{\pi}{3})\|_\sigma\\
 &\le C\bigl(\|f\|_\sigma+\|g\|_\sigma\bigr).
\end{aligned}
\end{equation}
Here $C$ depends only on $\kappa_0$ and is independent of $j$ or $\sigma$.
\end{lemma}
\begin{proof}
    Denote by $\widehat u$ the Fourier transform of $e^{\sigma t}u$
in $t$, with kernel $e^{-i\xi t}$, and use the same convention
for $f$ and $g$. Putting $\omega=-\sigma+i\xi$, we obtain
\[
 \widehat u_{zz}+\omega^2\widehat u=\widehat f,\qquad
 \widehat u_z(0)=0,\qquad
 \widehat u_z(\tfrac{\pi}{3})-\kappa_0\widehat u(\tfrac{\pi}{3})=\widehat g .
\]
Then we solve the boundary value problem in terms of the Green function as
\begin{equation}\label{gf:representation}
 \widehat u(\xi,z)=
 \int_0^{\tfrac{\pi}{3}} G_\omega(z,s)\widehat f(\xi,s)\,ds
 -\frac{\cos(\omega z)}{D(\omega)}\widehat g(\xi),
\end{equation}
where
\[
 G_\omega(z,s)=\frac{\cos(\omega z)}{D(\omega)}
 \left(\cos(\omega(\tfrac{\pi}{3}-s))-\frac{\kappa_0}{\omega}\sin(\omega(\tfrac{\pi}{3}-s))\right)
\]
for $z<s$ (for $z > s$ we use the symmetry) and
\[
D(\omega)=\omega\sin(\omega\tfrac{\pi}{3})+\kappa_0\cos(\omega\tfrac{\pi}{3}).
\]

For $\sigma$ satisfying \eqref{gf:weights} we have
$|\sin(\omega\tfrac{\pi}{3})|=\cosh(\xi\tfrac{\pi}{3})$ and
$|\cos(\omega\tfrac{\pi}{3})|=|\sinh(\xi\tfrac{\pi}{3})|$. Hence, for $\sigma\ge2|\kappa_0|$,
\[
 |D(\omega)|\ge (|\omega|-|\kappa_0|)\cosh(\xi\tfrac{\pi}{3})
       \ge \tfrac12 |\omega|\cosh(\xi\tfrac{\pi}{3}).
\]
Using $|\cos(\omega a)|,|\sin(\omega a)|\le e^{|\xi|a}$ for $a\ge0$, we find
\begin{align*}
 |\omega G_\omega(z,s)|+|\partial_\theta G_\omega(z,s)|
   &\le C e^{-|\xi||z-s|},\\
 \frac{|\omega\cos(\omega z)|+|\omega\sin(\omega z)|}{|D(\omega)|}
   &\le C e^{-|\xi|(\tfrac{\pi}{3}-z)} .
\end{align*}
It follows from \eqref{gf:representation} and the Cauchy--Schwarz
inequality that, uniformly in $\theta\in[0,\tfrac{\pi}{3}]$,
\[
 |\omega\widehat u(\xi,z)|+|\widehat u_z(\xi,z)|
 \le C\left(\|\widehat f(\xi,\cdot)\|_{L^2(0,\tfrac{\pi}{3})}
                         +|\widehat g(\xi)|\right).
\]
We integrate in $z$ and also use this inequality at $z=\tfrac{\pi}{3}$.
The Fourier transform of $e^{\sigma t}u_t$ is $\omega \widehat u$ and
$|\omega|\ge\sigma$, so that the Plancherel identity gives \eqref{gf:weighted}. 
\end{proof}

Now we will assume that $v$ (and all its first- and second-order derivatives), $h'$ and $h''$ decay to zero faster than every exponent. Under this assumption we will show that $v = 0$ identically for large $t$. Indeed define a smooth cut-off function $\chi$ such that $\chi(t) = 0$ for $t\leq T$ and $\chi(t) = 1$ for $t \geq T+1$ for some $T$ (we will choose it later). Then the function $v^\chi$ solves
\begin{align} 
 v^\chi_{tt} + v^\chi_{zz}
 &= f^\chi ,
 && 0<z< \tfrac{\pi}{3}, \label{eq:syschi1}\\[3pt]
 v^\chi_z&=0, && z=0, \label{eq:syschi2}\\[3pt]
 v^\chi_z-\frac{\sqrt3}{2} v^\chi
 &=g^\chi ,
 && z= \tfrac{\pi}{3}. \label{eq:syschi3}
\end{align}
Here the right-hand sides satisfy pointwise estimates
\[
    |f^\chi| \leq \epsilon |v^\chi(t,\pi/3)| + \epsilon \left\vert \int_t^{\infty} |v^\chi(s,\pi/3)| e^{\tfrac32 s} ds \right\vert + \epsilon |v_z^\chi| + |\nabla \chi \cdot \nabla v| + |\Delta \chi \cdot v|,
\]
and
\[
    |g^\chi| \leq \epsilon |v^\chi(t,\pi/3)|.
\]
Here we used the identity
\[
    h' = O(1) e^{3/2 t} v(t,\pi/3)
\]
in \eqref{eq:final-pde} and \eqref{eq:final-robin} taking into account the fast decay of $v$ and $h'$ (and their derivatives). The parameter $\epsilon$ can be made arbitrarily small by choosing $T$ sufficiently large. Next we apply Lemma \ref{lem:fourier} to $v^\chi$ and obtain
\[
 \sigma\|v^\chi\|_\sigma+\|\nabla v^\chi\|_\sigma
 +\sigma\|v^\chi(\cdot,\tfrac{\pi}{3})\|_\sigma    
 \le C\bigl(\|f^\chi\|_\sigma+\|g^\chi\|_\sigma\bigr).
\]
Here we assume that $\sigma$ is chosen large enough. Note that
\[
    \|\int_t^{\infty} |v^\chi(s,\pi/3)| e^{\tfrac32 s}\|_\sigma \leq \frac{1}{\sigma - 3/2} \|v^\chi(\cdot,\tfrac{3\pi}{2})\|_\sigma.
\]
Thus, choosing $\epsilon$ small and $\sigma$ large, we find that
\[
\sigma\|v^\chi\|_\sigma \leq C \| |\nabla \chi \cdot \nabla v| + |\Delta \chi \cdot v| \|_\sigma
\]
with $C$ independent of $T$ and $\sigma$. This implies
\[
    \sigma^2 e^{2\sigma (T+1)} \int_{T+1}^{\infty} \int_{0}^{\pi/3} v^2   \leq  \sigma^2 \int_{T+1}^{\infty} \int_{0}^{\pi/3} v^2 e^{2\sigma t} \leq C \frac{e^{2\sigma (T+1)}}{\sigma}.
\]
This is true for a fixed $T$ and arbitrarily large $\sigma$, which forces $v = 0$ for all large $t$. Thus, $v$ and $h'$ cannot decay too fast and the claim of the proposition now follows from \cite[Theorem 4]{naz}. Note that to apply \cite[Theorem 4]{naz} one needs to show that the right-hand sides in \eqref{eq:final-pde} and \eqref{eq:final-robin} have an improved decay compared to $v$. But this follows immediately since $h'$ and $h''$ decay exponentially as shown in \cite{kl}.

\section{Proof of the theorem}
In order to prove the main theorem, we consider the function $Q$ defined implicitly by
\begin{equation}\label{eq:flux}
 Q_x=\psi_x W_y-W\psi_{xy},\qquad
 Q_y=-\psi_x W_x+W\psi_{xx}.
\end{equation}
Indeed, differentiation gives
$\partial_y Q_x-\partial_x Q_y=\psi_x\Delta W-W\Delta\psi_x=0$.
The half-wave is simply connected, so the right-hand sides of
\eqref{eq:flux} determine $Q$ up to a constant. This function is continuously differentiable up to the boundary and its normal derivative along the surface is given by
\[
    \partial_n Q = - 2(r-\eta)^2 \frac{\eta''}{(1+\eta'^2)^{3/2}},
\]
while the tangential derivative along the surface is zero. Thus, we choose an additive constant so that $Q = 0$ along the surface. Furthermore, inside of the fluid we have
\[
\operatorname{div}(\psi_x^{-2}\nabla Q)=0\quad\text{in }\Omega.
\]
Then our goal is to show that $Q > 0$ in $\Omega$ and then the Hopf lemma would imply $\eta'' > 0$. Note that $Q_y = W \psi_{xx}$ below the crest, where $\psi_{xx} > 0$ and $W < 0$ by Lemma \ref{lem:crest-sign}. Then $Q_y < 0$ and since $Q = 0$ at the crest, we conclude $Q > 0$ everywhere below the crest. Along the open bottom we have $Q_x = -W \psi_{xy}$ with $\psi_{xy} > 0$ there. Similarly, below the trough line, we have $Q_y = W \psi_{xx}$ with $\psi_{xx} < 0$. Assume the only zero of $W$ appears at the bottom, say at $x = x_0$. Then for $x < x_0$ we have $W < 0$ and so $Q$ is increasing for $x < x_0$. For $x > x_0$ and below the trough we then have $W > 0$ and so $Q$ is decreasing there all the way to the surface, where it is zero. Then $Q > 0$ along the boundary excluding the surface (where $Q = 0$). A similar argument works if zero of $W$ appears at the trough line. In any case we see that $Q \geq 0$ along the boundary of $\Omega$ and the maximum principle forces $Q > 0$ there. The main result now follows from the Hopf lemma. The convexity at troughs is well known: indeed, one can apply the maximum principle to $\psi_y$, which attains its maximum at the trough. Then the Hopf lemma gives $\eta'' > 0$ there. This finishes the proof of the theorem.

\section{Proof of Lemma \ref{lem:crest-sign}}

We need to consider an auxiliary function $F = \frac{W}{\psi_x}$, which has the same inner nodal structure. The following central properties explain this choice:
\begin{equation}\label{eq:quotient}
\begin{aligned}
 \operatorname{div}\!\left(\psi_x^2\nabla F\right)&=0
     &&\text{in }\Omega,\\
 \partial_n F&=0
     &&\text{on the open surface arc}.
\end{aligned}
\end{equation}
As follows from Proposition \ref{lem:leading} there is a finite number of nodal arcs leaving the crest (at least one). Let us follow one such nodal arc, which by the ellipticity has to be connected with the boundary of $\Omega$. First we note that it can not lead to the crest forming a cycle. This would contradict the maximum principle. For the same reason it can not connect with the crest line. If it is connected with the surface, then a contradiction comes from the maximum principle applied to $F$. Thus, the only options are connections with either the bottom or the trough line. Note that the monotonicity of $W$ there implies the uniqueness of the zero, so that there can be only one nodal arc leaving the crest. Consider the region enclosed by the crest line, nodal arc, and the part of the bottom. Then $W$ is zero on the arc, negative at the bottom and $W_x = 0$ below the crest. Then by the maximum principle we conclude $W < 0$ there. This finishes the proof.

\end{document}